\pdfoutput=1
\documentclass{amsart}% option [draft] deactivates hyperlinks (in DVI)

\usepackage[mathscr]{eucal}% so-called Euler fonts, allows \mathscr
\usepackage{amssymb}% allows special arrows like >-> e.g.
\usepackage[dvipsnames]{xcolor} %changed to xcolor; color was giving ``incompatible color definition'' warnings
\usepackage[normalem]{ulem}% allows \sout to strike-out, cross-out text.
\usepackage{wasysym}
\usepackage{amsthm}% allows theorem* , e.g.
\usepackage{bbold}% allows \unit \mathbb{1}
\usepackage{comment}% allows multiple lines to be commented out
\usepackage{enumitem}% allows resuming enumerate
\usepackage{amsmath}% allows pmatrix
\usepackage{tikz-cd}
\usetikzlibrary{cd}
\usepackage{stmaryrd} %arrows!
\usepackage{etoolbox} %this is needed for the hack removing address indentation
\usepackage{microtype}
\usepackage{adjustbox}
\usepackage{ mathdots }%Allows opposite diagonal \dots
\usepackage{bbm}
\usepackage{mathtools}
\usetikzlibrary{decorations.pathmorphing} 

\usepackage{tcolorbox}

\usepackage{comment}% allows multiple lines to be commented out
\excludecomment{strongfiltrations}
\usepackage[unicode]{hyperref} %added unicode; was getting warnings otherwise

\definecolor{dark-red}{rgb}{0.5,0.15,0.15}
\definecolor{dark-blue}{rgb}{0.15,0.15,0.6}
\definecolor{dark-green}{rgb}{0.15,0.6,0.15}

\hypersetup{
    colorlinks, linkcolor=OliveGreen,
    citecolor=OliveGreen, urlcolor=OliveGreen
}

\usepackage[nameinlink,capitalise,noabbrev]{cleveref}

\numberwithin{equation}{section}% makes equation number contain the section
\usepackage[all]{xy}
\xyoption{line}
\usepackage{graphicx}
\usepackage{caption}
\newtheorem{Thm}[equation]{Theorem}

\newtheorem*{Thm*}{Theorem}
\newtheorem*{MainThm*}{Main Theorem}
\newtheorem{Prop}[equation]{Proposition}
\newtheorem{Lem}[equation]{Lemma}
\newtheorem{Cor}[equation]{Corollary}

\newtheorem*{Que*}{Question}

\theoremstyle{remark}
\newtheorem{Def}[equation]{Definition}

\newtheorem{Exa}[equation]{Example}

\newtheorem{Rem}[equation]{Remark}
\tikzset{
    labelrotatebelow/.style={anchor=north, rotate=90, inner sep=1.0mm}
}
\tikzset{
    labelrotateabove/.style={anchor=south, rotate=90, inner sep=1.0mm}
}
\SelectTips{cm}{10}

\newcommand{\nc}{\newcommand}
\nc{\dmo}{\DeclareMathOperator}

\usepackage{todonotes}

\nc{\overbar}[1]{\mkern 1.5mu\overline{\mkern-1.5mu#1\mkern-1.5mu}\mkern 1.5mu}

\nc{\pt}{\mathrm{pt}}
\nc{\kappaaux}{g}
\nc{\kappaCh}{{\kappaaux(\cat C_h)}}
\nc{\kappam}{{\kappaaux({\mathfrak m})}}
\nc{\kappaP}{\Gamma_{\cat P}\unit}
\nc{\kappaQ}{{\kappaaux(\cat Q)}}
\nc{\kappaCP}{{\kappaaux_{\cat C}(\cat P)}}
\nc{\kappaDP}{{\kappaaux_{\cat D}(\cat P)}}
\nc{\kappaCQ}{{\kappaaux_{\cat C}(\cat Q)}}
\nc{\kappaDQ}{{\kappaaux_{\cat D}(\cat Q)}}
\nc{\kappaphiB}{{\kappaaux(\phi(\cat B))}}
\nc{\kappaphiQ}{{\kappaaux(\varphi(\cat Q))}}

\dmo{\Sub}{Sub}
\dmo{\Proj}{Proj}
\dmo{\LMod}{LMod}
\dmo{\cell}{cell}
\nc{\Prst}{{\cat P}\mathrm{r^{st}}}
\nc{\Mack}[2]{\mathrm{Mack}_{#1}(#2)}
\dmo{\fin}{{fin}}
\dmo{\Sphere}{\mathbb{S}}
\dmo{\Alg}{Alg}
\dmo{\CAlg}{CAlg}
\nc{\HA}{{\rmH \hspace{-0.2em}\bbA}}
\nc{\HZ}{{\rmH \hspace{-0.2em}\bbZ}}
\nc{\HZbar}{{\rmH \hspace{-0.2em}\underline{\bbZ}}}
\nc{\Fp}{{\bbF_{\hspace{-0.1em}p}}}
\nc{\HFp}{{\rmH \hspace{-0.15em}\bbF_{\hspace{-0.1em}p}}}

\nc{\mathfrakp}{\mathfrak{p}}
\nc{\mathfrakq}{\mathfrak{q}}
\nc{\mathfrakS}{\mathfrak{S}}
\nc{\mathfrakT}{\mathfrak{T}}
\nc{\Z}{\mathbb{Z}}
\nc{\cF}{\mathcal{F}}
\nc{\hspec}[1]{\Spc^\mathrm{h}({#1})}

\newcommand{\Id}{\mathcal I}
\dmo{\Loc}{Loc}
\dmo{\Spc}{Spc}
\nc{\thickid}{\mathrm{thickid}}
\nc{\thick}[1]{\mathrm{thick}\langle #1 \rangle}
\nc{\thickt}[1]{\mathrm{thick}_\otimes\langle #1 \rangle}
\nc{\loct}[1]{\mathrm{Loc}_\otimes\langle #1 \rangle}
\dmo{\End}{End}
\dmo{\Mor}{Mor}
\dmo{\Hom}{Hom}
\dmo{\id}{id}
\dmo{\im}{im}
\dmo{\Ker}{Ker}
\dmo{\coker}{coker}
\dmo{\ind}{ind}
\dmo{\Ind}{Ind}
\dmo{\CoInd}{coind}
\dmo{\res}{res}
\dmo{\infl}{infl}
\dmo{\triv}{triv}
\dmo{\Tel}{Tel} %telescope
\dmo{\grMod}{grMod}%
\dmo{\Mod}{Mod}%
\dmo{\opname}{op}
\dmo{\SH}{\mathcal{S}\mathcal{H}}% ground name for cat of spectra
\dmo{\smallb}{b}% ground exponent for ``bounded''
\dmo{\Spec}{Spec}
\dmo{\supp}{supp}
\dmo{\Supp}{Supp}
\dmo{\cosupp}{cosupp}
\dmo{\Cosupp}{Cosupp}
\dmo{\hsupp}{hsupp}
\dmo{\esupp}{esupp}
\dmo{\qsupp}{qsupp}
\dmo{\eqsupp}{eqsupp}
\dmo{\Pinj}{Pinj}
\dmo{\Inj}{Inj}

\dmo{\Wide}{Wide}
\nc{\bbL}{\mathbb{L}}
\nc{\bbA}{\mathbb{A}}
\nc{\bbE}{\mathbb{E}}
\nc{\bbN}{\mathbb{N}}
\nc{\bbP}{\mathbb{P}}
\nc{\bbQ}{\mathbb{Q}}
\nc{\bbZ}{\mathbb{Z}}
\nc{\bbF}{\mathbb{F}}
\nc{\bbS}{\mathbb{S}}
\nc{\bbC}{\mathbb{C}}
\nc{\cat}[1]{\mathscr{#1}}%or: \nc{\cat}[1]{\mathcal{#1}}

\nc{\cA}{\mathcal{A}}
\nc{\cB}{\mathcal{B}}
\nc{\cC}{\mathcal{C}}
\nc{\cD}{\mathcal{D}}
\nc{\cE}{\mathcal{E}}
\nc{\cU}{\mathcal{U}}
\nc{\Soc}{\mathrm{Soc}}
\nc{\CB}{\mathbf{B}}

\nc{\sD}{\mathsf{D}}

\nc{\ihom}{{\underline{\hom}}}
\nc{\iHom}{\mathcal{H}\mathrm{om}}

\nc{\Mid}{\,\big|\,}
\nc{\SET}[2]{\big\{\,#1\Mid#2\,\big\}}
\nc{\unit}{\mathbb{1}}% unit for \otimes
\nc{\xra}{\xrightarrow}

\dmo{\Sp}{Sp}
\dmo{\Ho}{Ho}
\dmo{\Fin}{Fin}
\dmo{\add}{add}
\dmo{\Fun}{Fun}
\dmo{\Ext}{Ext}

\dmo{\Map}{Map}
\dmo{\Span}{Span}
\dmo{\N}{N}
\dmo{\Cat}{Cat}
\dmo{\colim}{colim}
\dmo{\hocolim}{hocolim}
\dmo{\Ch}{Ch}
\dmo{\Gr}{Gr}
\nc{\CA}{\cat A}
\nc{\CU}{\cat U}

\dmo{\Ab}{Ab}
\dmo{\Set}{Set}
\dmo{\ev}{ev}
\dmo{\Spcl}{Spcl}
\nc{\Funadd}{\Fun_{\add}}
\dmo{\proj}{proj}
\dmo{\cof}{cof}
\dmo{\deftensor}{Def^\otimes}
\dmo{\defcoid}{Def^{coid}}

\dmo{\dual}{dual}

\dmo{\Perf}{Perf}
\dmo{\tel}{tel}

\dmo{\rk}{rk}
\dmo{\fib}{fib}

\renewcommand{\leq}{\leqslant}
\renewcommand{\geq}{\geqslant}

\DeclareMathOperator{\fp}{fp}

\newcommand{\D}[1]{\mathsf{D}(#1)} %derived category

\makeatother

\newcounter{enum-resume-hack}
\Crefname{Thm}{Theorem}{Theorems}
\Crefname{Prop}{Proposition}{Propositions}
\Crefname{Lem}{Lemma}{Lemmas}
\Crefname{thmx}{Theorem}{Theorems}
\Crefname{Idea}{Idea}{Ideas}
\Crefname{Def}{Definition}{Definitions}
\Crefname{Rem}{Remark}{Remarks}
\Crefname{Cor}{Corollary}{Corollaries}

 \AddToHook{env/Thm/begin}{     \crefalias{equation}{Thm}}
\AddToHook{env/Exa/begin}{     \crefalias{equation}{Exa}}
\AddToHook{env/Prop/begin}{    \crefalias{equation}{Prop}}
\AddToHook{env/Lem/begin}{     \crefalias{equation}{Lem}}
\AddToHook{env/Cor/begin}{     \crefalias{equation}{Cor}}
\AddToHook{env/Conj/begin}{    \crefalias{equation}{Conj}}
\AddToHook{env/Rem/begin}{    \crefalias{equation}{Rem}}
\AddToHook{env/Def/begin}{    \crefalias{equation}{Def}}
\AddToHook{env/Idea/begin}{    \crefalias{equation}{Idea}}

\begin{document}

\title[A note on nilpotence theorems in tensor triangular geometry]{A note on nilpotence theorems in \\ tensor triangular geometry}

\author[Tobias Barthel]{Tobias Barthel}
\author[Anish Chedalavada]{Anish Chedalavada}

\date{\today}

\makeatletter
\patchcmd{\@setaddresses}{\indent}{\noindent}{}{}
\patchcmd{\@setaddresses}{\indent}{\noindent}{}{}
\makeatother

\address{Tobias Barthel, Max Planck Institute for Mathematics, Vivatsgasse 7, 53111 Bonn, Germany}
\email{tbarthel@mpim-bonn.mpg.de}
\urladdr{https://sites.google.com/view/tobiasbarthel/}

\address{Anish Chedalavada, Mathematics M\"{u}nster, Einsteinstrasse 62,
48149 M\"{u}nster, Germany}
\email{anish.chedalavada@uni-muenster.de}
\urladdr{https://femme-etale.github.io}

\begin{abstract}
    In this note, we prove an abstract version of the nilpotence theorem in tensor triangular geometry.
\end{abstract}

\maketitle

\setcounter{tocdepth}{1}

\vspace{-2em}
%\tableofcontents
\section{Results}

The nilpotence theorem of Devinatz--Hopkins--Smith \cite{DHS1988,HopkinsSmith} says that, in the category of spectra, $\otimes$-nilpotence of maps with compact source is detected by the family of Morava $K$-theories $K_p(n)$ for all primes $p$ and heights $0 \leq n \leq \infty$. Variants of this result have been found in a variety of other algebraic, geometric, and homotopical contexts as well (e.g., \cite{Neeman92,Thomason1997,Mathew2017,BGH2020,BBB2024pp}), motivating the question of whether an abstract version can be proven for a general rigidly-compactly generated tensor-triangulated category $\cat T$.   

\begin{Def}\label{def:detectnilpotence}
    A map $\alpha$ is called \emph{$\otimes$-nilpotent} if there exists some $n \ge 1$ with $\alpha^{\otimes n} = 0$. A collection of geometric tt-functor $(f_i^*\colon \cat T \to \cat S_i)_{i \in I}$ is said to \emph{detect $\otimes$-nilpotence of morphisms in $\cat T$ with compact source} if the following condition holds: For any map $\alpha\colon x \to Y$ in $\cat T$ with $x \in \cat T^c$ such that $f^*_{i}(\alpha)$ is $\otimes$-nilpotent for all $i \in I$, then $\alpha$ is $\otimes$-nilpotent.
\end{Def}

Throughout, we will assume that $\cat T$ \emph{admits an enhancement}, i.e., $\cat T$ arises from an underlying $\bbE_m$-2-ring for some $4 \leq m \leq \infty$ in the sense of \cite{BHR2026}. We show:

\begin{Thm}\label{thm:ttnilpotence}
    Suppose that $\cat T$ is a rigidly-compactly generated tt-category which admits an enhancement. Then there exists a family  $(f_{\cat B}^*\colon \cat T \to \cat S_{\cat B})$ of geometric tt-functors detecting the points $\cat B \in \Spc^h(\cat T^c)$ of the homological spectrum of $\cat T$, satisfying the following two properties:
        \begin{enumerate}
            \item $\cat S_{\cat B}$ is pointlike, i.e., both $\Spc^h(\cat S_{\cat B}^c)$ and hence $\Spc(\cat S_{\cat B}^c)$ are singletons;
            \item $(f_{\cat B}^*)_{\cat B \in \Spc^h(\cat T^c)}$ jointly detects tensor nilpotence of morphisms with compact source in $\cat T$.
        \end{enumerate}
\end{Thm}

A homological analogue of this theorem was proven previously by Balmer \cite{Balmer2020}, in which detection was established via homological functors taking values in abelian residue fields of $\cat T$. In light of this, our theorem provides a lift to a genuine tt-geometric statement of Balmer's abstract nilpotence theorem. 

The key ingredients in the proof are the relation between detection of $\otimes$-nilpotence with nil-conservativity (\cref{prop:nilpotencecriterion})\footnote{In the presence of the stronger assumption of $\cat T$ having enough tt-fields, a related result was also established in \cite[Proposition 9.4]{BCHZ2026}.}, the characterization of nil-conservativity in terms of the homological spectrum from our previous work \cite{BCHS2024}, and recent joint work \cite{BHR2026} realizing points of the spectrum geometrically. Along the way, we prove that the telescope of any pointed object admits a structure of weak ring. 

\subsection*{Acknowledgements}

We would like to thank Paul Balmer, Drew Heard, Logan Hyslop, Maxime Ramzi, and Luca Pol for helpful conversations on the topic of this paper. Both authors are grateful to the Max Planck Institute for Mathematics and are supported by the ERC under Horizon Europe~(grant~No.~101042990). The second author is funded by Germany's Excellence Strategy EXC 2044 390685587, Mathematics M\"{u}nster: Dynamics-Geometry-Structure.

\subsection*{AI declaration} No LLMs were used in the preparation of this manuscript.

\section{Proofs}

Consider an $\bbE_0$-algebra $(\alpha\colon \unit \to Z)$ in $\cat T$, i.e., a pointed object in $\cat T$. We denote the corresponding \emph{left telescope} of $\alpha$ by
    \begin{equation}\label{eq:ltel}
        \Tel(\alpha) \coloneqq \colim(\unit \xrightarrow{\alpha} Z \xrightarrow{\alpha \otimes \id} Z^{\otimes 2} \xrightarrow{\alpha \otimes \id \otimes \id} \ldots).
    \end{equation}
Suppose $f^*\colon \cat T \to \cat S$ is a geometric tt-functor. Then $f^*\Tel(\alpha) \simeq \Tel(f^*\alpha)$. This is because $f^*$ is symmetric monoidal and preserves all colimits.

\begin{Lem}\label{lem:teldetection}
    Let $f\colon x \to y$ be a morphism in a presentably $\mathbb{E}_m$-monoidal stable $\infty$-category $\cat T$ with $m \geq 2$. If $\alpha \otimes f = 0$, then $\Tel(\alpha)\otimes f =0$
\end{Lem}
\begin{proof}
    First, there is a reduction to the case that $x,y,Z$ are all compact. Indeed, let $\cat D$ be the full stable subcategory of $\cat T$ generated by $\unit, x,y,Z$ under tensor products and finite (co)limits, and consider the ind-extension
        \[
            \xymatrix{\Ind\cat D\ar[r] & \cat T \\
            \cat D. \ar[u] \ar[ru]}
        \]
    The assumption $\alpha \otimes f = 0$ thus transfers to $\Ind \cat D$. If we can prove the conclusion there, then the $\mathbb{E}_m$-monoidal and colimit preserving functor $\Ind \cat D\to \cat T$ implies the claim also for $\cat T$. 
    
    For the remainder of the proof, we may therefore assume that $x,y,Z \in \cat T^c$. Let us prove the auxiliary claim that, for any compact $c 
    \in \cat T^c$, precomposing with $\alpha$ induces a surjection
        \[
            \pi_0\Hom(Z\otimes c,\Tel(\alpha)\otimes y) \twoheadrightarrow \pi_0\Hom(c,\Tel(\alpha)\otimes y).
        \]
    To this end, pick some $g\colon c \to \Tel(\alpha)\otimes y$. By compactness of $c$, this factors through some $g_i\colon c \to Z^{\otimes i}\otimes y$. Then the composite
        \[
            Z\otimes c \xrightarrow{\id \otimes g_i} Z^{\otimes i+1}\otimes y \to \Tel(\alpha) \otimes y
        \]
    provides a lift of $g$ to $\pi_0\Hom(Z\otimes c,\Tel(\alpha)\otimes y)$, where the second map is the canonical one. This proves the auxiliary claim.
     
    The Milnor sequence thus gives an isomorphism
        \[
            \pi_0\Hom(\Tel(\alpha)\otimes x,\Tel(\alpha)\otimes y) \cong \varprojlim\nolimits_j\pi_0\Hom(Z^{\otimes j}\otimes x,\Tel(\alpha)\otimes y),
        \]
    since the corresponding $\lim^1$-term vanishes by our auxiliary claim applied to the objects $c = \Sigma Z^{\otimes j}\otimes x$ for varying $j$. Therefore, it suffices to show that the maps 
        \[
            Z^{\otimes j} \otimes x \to \Tel(\alpha) \otimes x \xrightarrow{\Tel(\alpha)\otimes f} \Tel(\alpha) \otimes y
        \]
    are null, for all $j \geq 1$. This is indeed the case, since each of these maps factors through $\alpha \otimes \id \otimes f$, which is null by hypothesis.
\end{proof}

\begin{Prop}\label{prop:telweakring}
    The telescope $\Tel(\alpha)$ admits the structure of a weak ring in $\cat T$.
\end{Prop}
\begin{proof}
    Consider the fiber sequence
        \[
            \fib(\alpha) \xrightarrow{\beta} \unit \xrightarrow{\alpha} Z.
        \]
    Since $\alpha \otimes \beta = \alpha \circ \beta = 0$, \cref{lem:teldetection} implies that $\Tel(\alpha) \otimes \beta = 0$. Therefore, we obtain the commutative diagram on the left side:
    \[
        \xymatrix{\Tel(\alpha) \ar[r]^-{\id \otimes \alpha} \ar[rd]_{\simeq} & \Tel(\alpha)\otimes Z \ar@{-->}[d]^{r_1}  && \Tel(\alpha) \otimes Z^{\otimes n} \ar[r]^-{r_n} \ar[d]_{\id_{\Tel(\alpha)} \otimes \alpha \otimes \id_{Z^{\otimes n}}} & \Tel(\alpha) \\
        & \Tel(\alpha) && \Tel(\alpha)\otimes Z^{\otimes (n+1)} \ar[ru]_{r_{n+1}}.} 
    \]
    Setting $r_0 = \id$, we may thus recursively define maps 
        \[
            r_{n+1}\coloneqq r_n \circ (r_1 \otimes \id) \colon \Tel(\alpha) \otimes Z^{\otimes (n+1)} \to \Tel(\alpha) \otimes Z^{\otimes n} \to \Tel(\alpha).
        \]
    By construction of $r_1$, we can readily check that they form a compatible sequence of maps $(r_n\colon \Tel(\alpha) \otimes Z^{\otimes (n)} \to \Tel(\alpha))_n$ (see the commutative diagram on the right above), i.e., they assemble to an element in the target of 
        \[
            \pi_0\Hom(\Tel(\alpha) \otimes \Tel(\alpha),\Tel(\alpha)) \twoheadrightarrow \varprojlim\nolimits_n\pi_0\Hom(\Tel(\alpha) \otimes Z^{\otimes n},\Tel(\alpha)).
        \]
    Surjectivity afforded by the Milnor sequence thus gives a multiplication map $m\colon \Tel(\alpha) \otimes \Tel(\alpha) \to \Tel(\alpha)$ which, by construction, is right unital.
\end{proof}

\begin{Rem}
    It is instructive to consider \cref{prop:telweakring} for the universal $\mathbb{E}_{0}$-algebra in presentably symmetric monoidal stable $\infty$-categories, namely the map $(\varnothing \to \{0\})$ viewed in $\Fun(\mathrm{Fin^{inj,op}}, \Sp)$. In this case, the above demonstrates that 
        \[
            \mathbb{S}[\mathrm{Inj}(-, \mathbb{N})] \hookrightarrow \mathbb{S}[\mathrm{Inj}(-, \mathbb{N} \sqcup 1)]
        \] 
    admits a retraction, where $\mathbb{S}[\mathrm{Inj}(-,y)]$ refers to the spectral presheaf of injections into a set $y$. This retraction is nonobvious to build explicitly even on the level of homotopy groups, although it is possible to derive a recursive formula for it.\footnote{We thank Maxime Ramzi for helpful discussions around this theme.}
    
    This retraction actually allows one to equip telescopes in \emph{any} additively symmetric monoidal $\infty$-category with the structure of a weak ring, since it takes place in the universal example of an $\mathbb{E}_{0}$-algebra in filtered-cocomplete additively symmetric monoidal $\infty$-categories (see for example \cite[\S 2.1]{chedalavada2026invariantcellnumberproperty}). This fact appears not to have been recorded thus far, even in the triangulated setting.
\end{Rem}

Using that $\unit$ is compact in $\cat T$, the next lemma is classical, see \cite[Lemma 2.4]{HopkinsSmith}:

\begin{Lem}\label{lem:nilpotencecriterion}
    A map $\alpha\colon \unit \to Z$ in $\cat T$ is $\otimes$-nilpotent if and only if $\Tel(\alpha) = 0$.
\end{Lem}

The next result relates \cref{def:detectnilpotence} to nil-conservativity, i.e., detection of weak rings. We will make use of the observation that, given some map $\gamma\colon x \to Y$ with $x$ dualizable in $\cat T$ and with adjoint $\hat{\gamma}\colon \unit \to \underline{\Hom}(x,Y)$, the resulting map $f^*(\gamma)\colon f^*x \to f^*Y$ is adjoint to $\widehat{f^*(\gamma)} \colon \unit \to \underline{\Hom}(f^*x,f^*Y)$ in $\cat S$.

\begin{Prop}\label{prop:nilpotencecriterion}
    Let $I$ be a set. Given an $I$-indexed collection $(f_i^*\colon \cat T \to \cat S_i)_{i \in I}$ of geometric tt-functors, the following are equivalent:
        \begin{enumerate}
            \item $(f_i^*)_{i \in I}$ jointly detects weak rings;
            \item $(f_i^*)_{i \in I}$ jointly detect $\otimes$-nilpotence of morphisms in $\cat T$ with compact source.
        \end{enumerate}
\end{Prop}
\begin{proof}
    We first show $(1) \implies (2)$. Consider a morphism $\alpha\colon x \to Y$ in $\cat T$ with compact source such that $f_i(\alpha)$ is $\otimes$-nilpotent for all $i \in I$. By adjunction, $\alpha$ is nilpotent if and only if the adjoint $\hat{\alpha}\colon \unit \to Z\coloneqq \underline{\Hom}(x,Y)$ is nilpotent. Applying \cref{lem:nilpotencecriterion} to $\hat{\alpha}$, this is the case if and only if $\Tel(\hat{\alpha}) = 0$. As noted in above, for any $i \in I$, we have $f_i^*(\Tel(\hat{\alpha})) = \Tel(\widehat{f_i^*(\alpha)}) = 0$, because $f_i^*(\alpha)$ and hence also $\widehat{f_i^*(\alpha})$ is $\otimes$-nilpotent. Assuming $(1)$, this then implies that $\Tel(\hat{\alpha}) = 0$, as desired. For the reverse implication, suppose $(2)$ holds and consider some weak ring $R$ in $\cat T$ with unit map $\eta\colon \unit \to R$. If $f_i^*(R) = 0$ for all $i \in I$, then also $f_i^*(\eta) =0$, so $\eta$ is $\otimes$-nilpotent. Therefore, $R$ itself is trivial, showing that $(f_i^*)_{i \in I}$ detects weak rings.
\end{proof}

\begin{Rem}\label{rem:nilconservativity}
    Let $\cat T$ be a rigid $\bbE_{m}$-2-ring for some $2 \leq m \leq \infty$, i.e., a rigidly-compactly generated $\bbE_m$-monoidal stable $\infty$-category. 
    As a consequence of the main result of \cite{Burklund2022pp}, a family of geometric functors $(f_i^*)_{i\in I}$ jointly detects weak rings in $\cat T$ if and only if it detects $\bbE_{k}$-rings in $\cat T$ for any finite $1 \leq k \leq m$. Indeed, any $\bbE_k$-ring has in particular the structure of a weak ring, giving one implication. For the converse, let $R$ be a weak ring in $\cat T$ with unit map $\eta$ and consider the fiber sequence $\Id \to \unit \xrightarrow{\eta} R$. For each finite $k$, we define $R^{(k)}$ via the cofiber sequence
        \[
            \Id^{\otimes k}\to \unit \xrightarrow{\eta^{(k)}} R^{(k)}; 
        \]
    in particular, we have $R \simeq R^{(1)}$. Using the weak ring structure on $R$, \cite[Theorem 1.5]{Burklund2022pp} supplies an $\bbE_{k}$-ring structure on $R^{(k+1)}$ with unit $\eta^{(k+1)}$ as long as $k \leq m$. We first claim that $R$ is a retract of $R \otimes R^{(k)}$. To prove this claim, note that the canonical composite $\Id^{\otimes k} \to \Id \to \unit$ induces a unital map $f^{(k)}\colon R^{(k)} \to R$. Using the weak ring structure on $R$, we thus obtain a commutative diagram
        \[
            \xymatrix{R \otimes R^{(k)} \ar[r]^-{\id\otimes f^{(k)}} & R\otimes R \ar[d]^m \\
            R \otimes \unit \ar[u]^{\id\otimes \eta^{(k)}} \ar[ru]_{\id\otimes \eta} \ar[r]_-{\cong} & R,}
        \]
    supplying the desired retraction.

    Now suppose that $f_i^*(R) = 0$ for all $i \in I$. Since these functors are compatible with the construction of $R^{(k+1)}$, we deduce that $f_i^*(R^{(k+1)}) \simeq (f_i^*R)^{(k+1)} = 0$ for all $i\in I$, hence $R^{(k+1)}=0$ because the $f_i^*$ jointly detect $\bbE_k$-rings by assumption. By the retract argument above, this implies $R = 0$, as desired.

    In contrast, nil-conservativity is in general not equivalent to $\bbE_{\infty}$-nil-conservativity, as witnessed by the May nilpotence theorem proven by Mathew, Naumann, and Noel \cite{MNN2015}: $p$-local $\bbE_{\infty}$-ring spectra are already detected in $K(0)$ and $K(\infty)$, but these do not detect any of the intermediate weak rings $K(n)$ for $0 < n < \infty$. 
\end{Rem}

\begin{Cor}\label{cor:nilpotencespch}
    A collection $(f_i^*\colon \cat T \to \cat S_i)_{i \in I}$ of geometric tt-functors jointly detects $\otimes$-nilpotence of morphisms in $\cat T$ with compact source if and only if the induced map
        \[
            \textstyle\varphi^h \coloneqq \sqcup_{i \in I}\Spc^h(f_i^*)\colon \bigsqcup_{i \in I}\Spc^h(\cat S_i^c) \to \Spc^h(\cat T^c)
        \]
    is surjective. Here, $\sqcup$ denotes the coproduct in the category of topological spaces.
\end{Cor}
\begin{proof}
    Theorem 1.9 in \cite{BCHS2024} shows that a family of geometric tt-functors $(f_i^*)_{i \in I}$ is jointly nil-conservative if and only if the induced map $\varphi^h$ on spectra is surjective. The claim thus follows from combining this with the equivalence established in \cref{prop:nilpotencecriterion}.
\end{proof}

\begin{Rem}\label{rem:alternative}
    A version of the reverse implication of this result also admits a direct proof purely at the level of tensor triangulated categories; we include a sketch: Suppose $(f_i^*\colon \cat T \to \cat S_i)_{i \in I}$ is a collection of geometric tt-functors such that $\varphi^h = \sqcup_{i \in I}\varphi_i^h$ is surjective. For any given $\cat B \in \Spc^h(\cat T^c)$ there exists some $i \in I$ and $\cat C \in \Spc^h(\cat S_i^c)$ such that $\varphi_i^h(\cat C) = \cat B$. Denote the (ind-)Freyd envelopes of $\cat T^c$ and $\cat S_i^c$ by $\cat A(\cat T^c)$ and $\cat A(\cat S_i^c)$, respectively. Writing $\cat A(\cat T;\cat B)$ and $\cat A(\cat S_i;\cat C)$ for the corresponding homological residue fields, we obtain a commutative diagram
        \[
            \xymatrix{\cat T \ar[r] \ar[d]_{f_i^*} & \cat A(\cat T) \ar[r] \ar[d]^{\hat{F}_i} & \cat A(\cat T;\cat B) \ar@{-->}[d]^{\bar{F}_i} \\
            \cat S_i \ar[r] & \cat A(\cat S_i) \ar[r]  & \cat A(\cat S_i;\cat C).}
        \]
    Indeed, we have $\cat B = \SET{M \in \cat A(\cat T^c)^{\fp}}{\hat{F}_i(M) \in \cat C}$, so the desired factorization $\bar{F}_i$ exists. By construction, $\bar{F}_i$ is symmetric monoidal, exact, colimit-preserving; moreover, it preserves finitely presented objects and is conservative on those. It follows that $\bar{F}_i$ is faithful on $\cat A(\cat T;\cat B)^{\fp}$. In fact\footnote{We are grateful to Paul Balmer for pointing out this argument supplying the crucial extension of faithfulness thanks to \cite[Proposition A.6]{BKS}.}, the proof of \cite[Proposition A.6]{BKS} shows that $\bar{F}_i$ is also faithful on $\cat A(\cat T;\cat B)$ itself. 

    Now suppose $\alpha\colon x \to Y$ is a map in $\cat T$ with $x \in \cat T^c$ such that $f^*_{i}(\alpha) = 0$ for all $i \in I$. By the above argument, $\alpha$ is then also zero in $\cat A(\cat T;\cat B)$ for all $\cat B \in \Spc^h(\cat T^c)$, which by Balmer's nilpotence theorem \cite{Balmer2020} implies $\alpha$ is $\otimes$-nilpotent, as desired.
\end{Rem}

\begin{Rem}\label{rem:patchdensity}
    There is an analogue of \cref{cor:nilpotencespch} for essentially small tt-categories \cite{BalmerGallauer}: Suppose $\cat K$ is an essentially small rigid tt-category and let $(F_i\colon \cat K \to \cat L_i)_{i \in I}$ be a collection of tt-functors, then the following are equivalent:
        \begin{enumerate}
            \item $(F_i)_{i \in I}$ jointly detect $\otimes$-nilpotence of morphisms that are $\otimes$-nilpotent on their cones;
            \item $\bigcup_{i \in I}\im(\Spc(F_i))) \subseteq \Spc(\cat K)$ is dense in the constructible topology. 
        \end{enumerate}
    One may therefore ask for a good supply of constructibly-dense subsets of the spectrum. For any spectral space $X$, the set of locally closed points in $X$ is dense in the constructible topology on $X$, see \cite[4.5.20(ii)]{DST2019}; in fact (\cite[Corollary 8.19(ii)]{DST2019}), if $X$ is in addition Noetherian, then a subset of $X$ is constructibly dense if and only if it contains all locally closed points of $X$. By Hochster duality,  the set of weakly visible points (\cite[Definition 2.1]{BHS2023}) is also constructibly dense in $X$. 
    
    Now suppose $\cat T$ is a rigidly-compactly generated tt-category and set $\cat K \coloneqq \cat T^c$. Therefore, in order to detect $\otimes$-nilpotence of morphisms that are $\otimes$-nilpotent on their cones in $\cat T^c$ by point-like tt-categories, it suffices to realize the weakly visible (or the locally closed) points of $\Spc(\cat T^c)$ geometrically. Since a point $\cat P$ in $\Spc(\cat T^c)$ is weakly visible if and only if there exists $a \in \cat T^c/\cat P$ with $\supp(a) = (0)$, this can at the very least be achieved in formal tt-geometry \cite{HeardNielsen2026pp}. 
\end{Rem}

\begin{proof}[Proof of \cref{thm:ttnilpotence}]
    The existence of the family $(f_{\cat B}^*\colon \cat T \to \cat S_{\cat B})$ satisfying the first property is the content of \cite[Theorem C]{BHR2026}. In addition, the same reference shows that, for each $\cat B \in \Spc^h(\cat T^c)$, the induced map on homological spectra
        \[
            \Spc^h(f_{\cat B}^*)\colon \Spc^h(\cat S_{\cat B}^c) \to \Spc^h(\cat T^c)
        \]
    has image precisely $\{\cat B\}$. We are thus in a position to apply \cref{cor:nilpotencespch}, furnishing the second property. 
\end{proof}

We conclude this note with two examples to illustrate the main result.

\begin{Exa}\label{exa:algebra}
    Let $\cat T = \D{\Z}$ and write $\bbP$ for the set of prime numbers, viewed as the subset of locally closed points in $\Spc(\D{\Z}^c) \cong \Spec(\Z)$ via the comparison map. Consider the residue fields 
        \[
            \kappa(\mathfrakp) = 
                \begin{cases}
                    \bbF_p & \mathfrakp = (p), \quad p \in \bbP; \\
                    \bbQ & \mathfrakp = (0).
                \end{cases}
        \]
    Since $\bbP \subseteq \Spec(\Z)$ is patch-dense, the collection of geometric base-change functors $(-\otimes \bbF_p)_{p \in \bbP}$ detect $\otimes$-nilpotence of morphisms in $\D{\Z}^c$ as in \cref{rem:patchdensity}; the condition of being $\otimes$-nilpotent on the cone turns out to be redundant here. If we add $-\otimes \bbQ$  to the collection, then it is not difficult to see that the collection detects weak ring objects in $\D{\Z}$. As a special case of \cref{prop:nilpotencecriterion}, we thus recover the Hopkins--Neeman nilpotence theorem \cite{Hopkins1987,Neeman92} for $\D{\Z}$. 

    More generally, we remark that for the Zariski spectrum of a commutative ring $R$, the locally closed points are precisely the Goldman ideals, i.e., those ideals $I$ in $R$ for which $R/I$ is a domain whose fraction field is finitely generated over $R/I$ as an algebra. 
\end{Exa}

\begin{Exa}\label{exa:topology}
    Let $\cat T = \Sp_{(p)}$ be the category of $p$-local spectra. Since the collection of finite height prime ideals form a constructibly dense subset of $\Spc(\Sp_{(p)}^c)$, missing only the non-weakly visible point at $\infty$, the collection of Morava $K$-theories $(K(n))_{n \in \bbN}$ jointly detect $\otimes$-nilpotence of morphisms between \emph{finite} spectra, see \cite[Example 4.1]{BalmerGallauer} In order to detect $\otimes$-nilpotence of morphisms in $\Sp_{(p)}$ with finite source, we must also include $K(\infty) = H\bbF_p$; this is the ($p$-local) nilpotence theorem of Devinatz--Hopkins--Smith \cite{DHS1988,HopkinsSmith}. 
\end{Exa}

%\newpage
\bibliographystyle{alpha}
\bibliography{reference}

\end{document}